\documentclass[11pt]{article}
\usepackage{amsfonts,amssymb,amsmath,mathrsfs,amsthm}
\usepackage{color}
\usepackage[colorlinks, linkcolor=blue, citecolor=blue]{hyperref}
\usepackage{graphicx}
\usepackage[T1]{fontenc}
\usepackage{hyperref}
\usepackage{caption}

\hypersetup{
    colorlinks=true,
    linkcolor=blue,
    filecolor=blue,
    urlcolor=blue,
    citecolor=blue
}

\allowdisplaybreaks[4]

\allowdisplaybreaks

\newtheorem{con0}{Theorem}[section]
\newtheorem{thm0}{Theorem}[section]
\newtheorem{exa0}{Theorem}[section]
\newtheorem{con1}[con0]{Condition}
\newtheorem{lem1}[thm0]{Lemma}
\newtheorem{thm1}[thm0]{Theorem}
\newtheorem{cor1}[thm0]{Corollary}
\newtheorem{pro1}[thm0]{Proposition}
\newtheorem{rem1}[thm0]{Remark}
\newtheorem{ass1}[thm0]{Assumption}
\theoremstyle{definition}
\newtheorem{def1}[thm0]{Definition}
\newtheorem{exa1}[exa0]{Example}

\def\benumerate{\begin{enumerate}}\def\eenumerate{\end{enumerate}}
\def\bitemize{\begin{itemize}}\def\eitemize{\end{itemize}}

\def\beqlb{\begin{eqnarray}}\def\eeqlb{\end{eqnarray}}
\def\beqnn{\begin{eqnarray*}}\def\eeqnn{\end{eqnarray*}}
\def\beqa{\begin{equation}}\def\eeqa{\end{equation}}
\def\beqaa{\begin{equation*}}\def\eeqaa{\end{equation*}}

\def\eqref#1{{\rm(\ref{#1})}}

\def\bproof{\begin{proof}~}\def\eproof{\qed\end{proof}}
\def\qed{\hfill$\square$\smallskip}

\def\mrm{\mathrm}

\def\d{\mrm{d}}

\begin{document}
\noindent{\bf\LARGE Near-critical asymptotics and duality}

\medskip

\noindent{\bf\LARGE in the generalized Derrida-Retaux model}

\bigskip

\noindent{Yucheng Lyu}

\medskip{\small

\noindent{\it Laboratory of Mathematics and Complex Systems, School of Mathematical Sciences,}

\noindent{\it Beijing Normal University, Beijing 100875, China}

\noindent{Emails: \tt lyuyc@mail.bnu.edu.cn}

\bigskip

\noindent\textbf{Abstract:}
We study the near-critical behaviour of the generalized Derrida--Retaux model on a Galton--Watson tree with a geometric offspring distribution. 
Under suitable assumptions, for geometric-type and exponential-type initial distributions,
we establish the dual Derrida--Retaux conjecture by deriving precise square-root asymptotics for the decay rate of the first moment below criticality. 
We also give a new proof of the Derrida--Retaux conjecture for the free energy above criticality.
Using a discrete energy method, 
we show that both asymptotic constants are determined by the same derivative of the limiting energy and that their product depends only on the mean offspring number.
\bigskip


\smallskip


}

\medskip
\noindent\textbf{Statement on AI usage.}
The proof strategies were developed by the author.
ChatGPT suggested the term ``discrete energy''
and assisted with checking calculations.
The author has carefully reviewed the manuscript
and takes full responsibility for its content.

\bigskip


\section{Introduction}

\setcounter{equation}{0}
The \emph{Derrida--Retaux model}, hereafter referred to as the \emph{DR model}, is defined by a discrete-time max-type recursion on a binary tree.
It was introduced by Derrida and Retaux~\cite{DeR14} as a toy model for the depinning transition in the strong-disorder limit.

We consider the \emph{generalized DR model} on a Galton--Watson tree.
Let $\nu_0$ be a probability distribution on $\mathbb{R}_+:=[0,\infty)$
with finite first moment.
Let $\eta$ be an integrable random variable with values in $\{1,2,\dots\}$ and $\mathbb{E}\eta>1$,
and let $Z$ be an independent random variable with $P(Z>0)=1$ and $\mathbb{E}[(\log Z)_+]<\infty$.
For $n\ge0$, let $(X_n^{(k)})_{k\ge1}$ be i.i.d.\ with law $\nu_n$, independent of $(\eta,Z)$, and let $\nu_{n+1}$ be the law of
\beqlb\label{eq:DRG}
X_{n+1}=\Big(\sum_{k=1}^{\eta}X_n^{(k)}-Z\Big)_+ .
\eeqlb
Its \emph{free energy} is
\beqlb\label{eq:free}
F(\nu_0):=\lim_{n\to\infty}(\mathbb{E}\eta)^{-n}\mathbb{E}(X_n)\in[0,\infty).
\eeqlb

When $Z=1$, the recursion~\eqref{eq:DRG} arises in the study of spin glasses~\cite{CEGM84b},
parking on random trees~\cite{CuH22,GoP19} and iterations of random variables~\cite{LiR99}.
It also falls within the framework of max-type recursive distributional equations
surveyed by Aldous and Bandyopadhyay~\cite{AiB05}.

For a fixed probability distribution $\nu$ on $(0,\infty)$ with finite first moment,
consider $\nu_0=(1-p)\delta_0+p\nu$ with $p\in[0,1]$. 
Write $F(p):=F(\nu_0)$ and define the critical point
\[
 p_c:=\inf\{p\in(0,1]:F(p)>0\},
\]
with $\inf\varnothing=+\infty$.
Throughout this discussion, we assume that $0<p_c<1$.
The model is supercritical, critical or subcritical
according to whether $p>p_c$, $p=p_c$ or $p<p_c$.

We first recall the two near-critical conjectures for the DR model
on a deterministic $d$-ary tree. In~\eqref{eq:DRG}, this amounts to taking
$\eta=d$ for a fixed integer $d\geq2$ and $Z=1$.
The case $d=2$ is the original model of Derrida and Retaux~\cite{DeR14}.

On the supercritical side, the \emph{DR conjecture}~\cite{DeR14}
predicts that, under suitable moment assumptions on $\nu$,
\[
 F(p)=\exp\left\{-\frac{C(\nu)+o(1)}{\sqrt{p-p_c}}\right\},
 \quad p\downarrow p_c,
\]
where $C(\nu)>0$ for fixed $d$.
Chen et al.~\cite{CDDHS21} established the conjectured exponent $1/2$
under suitable moment conditions.
More recently, Chen~\cite{Che26} proved, under suitable assumptions
on $\nu$, that the free energy is infinitely differentiable in $p$,
thereby showing that the phase transition is of infinite order.

On the subcritical side, the free energy vanishes,
and it is natural to study the decay rate of the first moment.
Chen, Hu and Shi~\cite{CHS_dual} formulated the \emph{dual DR conjecture},
which is the counterpart of the DR conjecture in the nearly
subcritical regime $p\uparrow p_c$.
Under suitable moment assumptions on $\nu$, it predicts that, for every $0<p<p_c$,
\beqa\label{eq:dual}
\mathbb{E}(X_n)=\exp\{-(\kappa(p)+o(1))n\},\quad n\to\infty,
\quad
\kappa(p)=(p_c-p)^{1/2+o(1)},\quad p\uparrow p_c.
\eeqa
Chen, Hu and Shi~\cite{CHS_dual} obtained two-sided bounds
on the exponential decay of $\mathbb{E}(X_n)$, leaving open
the existence of the limit defining $\kappa(p)$.

The two conjectures predict opposite exponents for $\log(1/F(p))$
and $\kappa(p)$, namely $-1/2$ and $1/2$, respectively.
In a recent work~\cite[Theorem 1.3]{Kor26},
the DR conjecture and its dual counterpart were established
for the classical integer-valued DR model on a deterministic
$d$-ary tree under suitable moment assumptions.
In particular, the product of the two leading constants
was shown to be $2\pi\log d$.

Our results establish the same duality relation for a class
of two-dimensional recursive systems arising from the
generalized DR model on a Galton--Watson tree with
geometric offspring.
In our setting, both constants are determined by the
derivative of the limiting energy at criticality.

We assume that the number of offspring $\eta$ has the geometric distribution $\mathcal{G}(\theta)$ given by
$P(\eta=k)=\theta(1-\theta)^{k-1}$ for $k\geq1$, where $\theta\in(0,1)$.
Then the continuous linear fractional distributions are preserved by~\eqref{eq:DRG}, 
and so are the linear fractional distributions when $Z$ is integer-valued~\cite{LiZhexp,LZAB,AHM}.
For these two families, Alsmeyer et al.~\cite{AHM} proved
the DR conjecture under suitable assumptions.
They showed that a suitable transformation of the distribution
parameters reduces the recursions for both families to
\beqlb\label{eq:rec}
(u_0,v_0)\in(0,\infty)\times(a,\infty),\quad
(u_{n+1},v_{n+1})=(u_n\Psi(v_{n+1}),\,u_n+v_n),
\eeqlb
where $\Psi:I=(a,\infty)\to(0,\infty)$ and $a=a(\theta, Z)<0$ is determined by $\theta$ and $Z$.
Here $u_n$ is proportional to $\mathbb{E}(X_n)$ and $v_n$ is affine in $\mathbb{E}(X_n\mid X_n>0)$.
Throughout, $\Psi$ satisfies
\begin{equation}\label{hyp:H}
\Psi \text{ is a bounded, non-decreasing } C^2 \text{ function with } \Psi(0)=\Psi'(0)=1.
\end{equation}
For the study of the free energy, we further assume that,
with $m:=\lim_{x\to\infty}\Psi(x)\in(1,\infty)$,
\beqlb\label{hyp:T}
\sum_{i=1}^{\infty}[m-\Psi(\kappa^i)]<\infty,\quad \forall \kappa>1.
\eeqlb
The analogue of the free energy is
\beqa\label{eq:Fuv}
F(u_0,v_0):=\lim_{n\to\infty}\frac{u_n}{m^n}\in[0,\infty),
\eeqa
which is proportional to $F(\nu_0)$~\cite{AHM}.
For the generalized DR model considered here,
$m=\mathbb{E}\eta=1/\theta$.

The phase transition is described by a \emph{critical curve} $h$.
By~\cite[Theorem 1.1 and Proposition 4.1]{AHM}, there is
a unique continuous function $h:I\to[0,\infty)$ satisfying
$0<h(x)\leq-x$ for $a<x<0$ and $h(x)=0$ for $x\geq0$
such that
\beqa\label{eq:inv}
h\bigl(x+h(x)\bigr)=\Psi\bigl(x+h(x)\bigr)h(x),
\quad x\in(a,0].
\eeqa
Moreover, $h(x)\sim x^2/2$ as $x\uparrow0$.
By~\cite[Theorem 1.1 and Lemma 3.1]{AHM}, if $u_0>h(v_0)$, the orbit is
supercritical and both $u_n$ and $v_n$ tend to $+\infty$.
If $u_0=h(v_0)$, the orbit is critical, with $u_n\downarrow0$ and $v_n\uparrow0$.
If $u_0<h(v_0)$, the orbit is subcritical, with $u_n\downarrow0$ and
$v_n\uparrow v_\infty$ for some $v_\infty\in(a,0)$.
Under~\eqref{hyp:T}, $F(u_0,v_0)>0$ exactly in the
supercritical region~\cite[Proposition 1.2]{AHM}.

Alsmeyer et al.~\cite[Section 5]{AHM} related the free energy
near criticality to the minimum of $u_n$ along a supercritical orbit.
On the other hand, the decay rate of the first moment in the
subcritical regime is determined by the limit of $v_n$.
The main difficulty is to relate these two quantities,
which arise from different long-time behaviours of the recursion.

To relate them, we introduce the \emph{discrete energy} $E$ given by
\beqa\label{eq:VE}
V(v):=\int_0^v[\Psi(s)-1]\d s,\quad
E(u,v):=u-V(v).
\eeqa
Along each orbit, $E$ is non-decreasing and its one-step increment
is $O(u_n^2)$ near the origin.
Summing these increments along the critical orbit also yields
the cubic term in the expansion of $h$ at zero; see Theorem~\ref{thm:hcubic}.

Fix $v^*\in(a,0)$ and let $u^*=h(v^*)$.
For $\alpha>0$, let $(u_n^\alpha,v_n^\alpha)_{n\geq0}$ denote the orbit
starting from $(\alpha,v^*)$ and set
\[
v_\infty(\alpha):=\lim_{n\to\infty}v_n^\alpha.
\]
By~\cite[Lemma 3.1]{AHM}, $v_\infty(\alpha)\in(a,0)$ for $0<\alpha<u^*$
and $v_\infty(u^*)=0$.
For $\varepsilon>0$, we write
\[
 (u_n^{\varepsilon\pm},v_n^{\varepsilon\pm})
 :=(u_n^{u^*\pm\varepsilon},v_n^{u^*\pm\varepsilon}),
 \qquad n\geq0,
\]
where the minus sign is used only for $0<\varepsilon<u^*$.
For $0<\alpha\leq u^*$, define the limiting energy by
\[
 G(\alpha):=\lim_{n\to\infty}E(u_n^\alpha,v_n^\alpha)
 =-V(v_\infty(\alpha)).
\]
Since $G(u^*)=0$ and $V(v)\sim v^2/2$ as $v\uparrow0$,
a finite, strictly positive left derivative of $G$ at $u^*$
would imply a square-root asymptotic for $v_\infty(\alpha)$
as $\alpha\uparrow u^*$.
Our first result establishes this property and gives the leading constant.

\begin{thm1}\label{thm:sub}
Assume~\eqref{hyp:H}.
Then there exists $\varepsilon_0>0$ such that, with
$I_1=[u^*-\varepsilon_0,u^*]$, we have
\begin{equation}\label{eq:Gregular}
 G\in C^{1,1/2}(I_1),\quad \inf_{\alpha\in I_1}G'(\alpha)>0.
\end{equation}
The derivative at the right endpoint is understood as the left derivative. Let
\[
 c_E(v^*):=G'(u^*)\in(0,\infty),\quad
 v_\infty^{\varepsilon-}:=v_\infty(u^*-\varepsilon).
\]
Then, as $\varepsilon\downarrow0$,
\begin{equation}\label{eq:submain}
 V(v_\infty^{\varepsilon-})={c_E}(v^*)\varepsilon+O(\varepsilon^{3/2}),\quad 
 v_\infty^{\varepsilon-}=-\sqrt{2{c_E}(v^*)\varepsilon}+O(\varepsilon).
\end{equation}
Moreover, the function $v_\infty$ is differentiable on $I_1\setminus\{u^*\}$ and, as $\varepsilon\downarrow0$,
\begin{equation}\label{eq:ellprime}
 v_\infty'(u^*-\varepsilon)
 =\sqrt{\frac{{c_E}(v^*)}{2\varepsilon}}+O(1).
\end{equation}
The $O$ constants above depend only on $v^*$ and $\Psi$.
\end{thm1}

We first explain how Theorem~\ref{thm:sub} is related to
the dual DR conjecture~\eqref{eq:dual}.
For $0<\varepsilon<u^*$, averaging the logarithms of the
ratios $u_j/u_{j-1}=\Psi(v_j)$ in~\eqref{eq:rec} gives
\begin{equation}\label{eq:kappaminus}
 \kappa^-_\varepsilon:=
 -\lim_{n\to\infty}\frac{1}{n}\log u_n^{\varepsilon-}
 =-\log\Psi(v_\infty^{\varepsilon-}).
\end{equation}
Since $-\log\Psi(x)=-x+O(x^2)$ as $x\uparrow0$,
it follows from~\eqref{eq:submain} that
\beqa\label{eq:kappasqrt}
 \kappa^-_\varepsilon=\sqrt{2c_E(v^*)\varepsilon}
 +O(\varepsilon),\quad \varepsilon\downarrow0.
\eeqa

We now interpret~\eqref{eq:kappasqrt} in terms of the
generalized DR model.
Recall that $\nu_0=(1-p)\delta_0+p\nu$, where $\nu$ is
a fixed geometric or exponential distribution.
In the geometric case we assume that $Z$ is integer-valued.
Suppose that $0<p_c<1$.

Under the reparametrization of~\cite[Propositions 2.5 and 2.11]{AHM},
$v_0=v^*$ is independent of $p$ and $u_0=\alpha$
is proportional to $p$.
Since $\alpha=h(v^*)=u^*$ at $p=p_c$, we have $v^*<0$ and
\[
 \frac{\alpha}{u^*}=\frac{p}{p_c}.
\]
Moreover, since $u_n^\alpha$ is proportional to
$\mathbb{E}(X_n)$, for $0<p<p_c$ we have
\[
 \kappa(p):=-\lim_{n\to\infty}\frac{1}{n}\log\mathbb{E}(X_n)
 =\kappa^-_\varepsilon,\quad
 \varepsilon=\frac{u^*}{p_c}(p_c-p).
\]
It follows from~\eqref{eq:kappasqrt} that
\[
 \kappa(p)=\sqrt{\frac{2u^*c_E(v^*)}{p_c}}\,
 (p_c-p)^{1/2}+O(p_c-p),
 \quad p\uparrow p_c.
\]
This gives a precise form of the dual DR conjecture~\eqref{eq:dual} for these two families, with an explicit leading constant and an error estimate.

In view of~\eqref{eq:kappasqrt}, it is natural to ask how $c_E(v^*)$ varies along the critical curve.
The next theorem gives a product representation of $c_E$ along the critical orbit
and relates its values at successive points.
Set $f(x):=x+h(x)$ for $a<x<0$.

\begin{thm1}\label{thm:recurrence}
Assume~\eqref{hyp:H}. Then $h\in C^1((a,0))$ and $f'(x)>0$ for $a<x<0$.
Set $D(x):=\Psi(f(x))/f'(x)$.
For each $v^*\in(a,0)$, let $v_0^*=v^*$ and $v_{j+1}^*=f(v_j^*)$ for $j\geq0$.
Then the following infinite product converges and satisfies
\begin{equation}\label{eq:product}
 A(v^*):=\prod_{j=0}^{\infty}D(v_j^*)
 =\prod_{j=0}^{\infty}
 \frac{\Psi(v_{j+1}^*)}{1+h'(v_j^*)}
 =c_E(v^*).
\end{equation}
In particular,
\begin{equation}\label{eq:cErecurrence}
 c_E(x)=D(x)c_E(f(x)),\quad a<x<0.
\end{equation}
\end{thm1}

We now approach the critical curve from above.
It turns out that the same constant $c_E(v^*)$
in~\eqref{eq:kappasqrt} also determines the asymptotic
behaviour of the free energy in the nearly supercritical regime.

For $\varepsilon>0$, recall that $(u_n^{\varepsilon+},v_n^{\varepsilon+})_{n\geq0}$
denotes the supercritical orbit starting from
$(u^*+\varepsilon,v^*)$.
In the notation of~\cite[Eq.~(5.2)]{AHM},
Proposition~\ref{prop:transmission} and
Theorem~\ref{thm:recurrence} give
\[
 c_\star(v^*)=\lim_{\varepsilon\downarrow0}
 \frac{\min_{n\geq0}u_n^{\varepsilon+}}{\varepsilon}
 =c_E(v^*)=G'(u^*)=A(v^*).
\]
Thus, the coefficient governing the minimum along a
supercritical orbit coincides with the left derivative
of the limiting energy at criticality and admits a
product representation along the critical orbit.
This leads to the following expression for the asymptotic
constant in the DR conjecture.

\begin{thm1}\label{thm:super}
Assume~\eqref{hyp:H} and~\eqref{hyp:T}.
Then for every fixed $v^*\in(a,0)$,
\begin{equation}\label{eq:DRmain}
 \lim_{\varepsilon\downarrow0}\sqrt{\varepsilon}\,
 \log F(h(v^*)+\varepsilon,v^*)
 =-\pi\sqrt{\frac{2}{c_E(v^*)}}\log m.
\end{equation}
\end{thm1}

In particular, the constant $C_{v^*}$ in~\cite[Theorem 1.3]{AHM}
is given by $\pi\sqrt{2/c_E(v^*)}\log m$.

Since the same constant $c_E(v^*)$ appears in
both~\eqref{eq:kappasqrt} and~\eqref{eq:DRmain},
combining Theorems~\ref{thm:sub} and~\ref{thm:super}
yields the following duality relation.

\begin{cor1}\label{cor:duality}
Assume~\eqref{hyp:H} and~\eqref{hyp:T} and fix $v^*\in(a,0)$.
Let $\kappa^-_\varepsilon$ be as in~\eqref{eq:kappaminus}
and set
\[
 F^+_\varepsilon:=F(u^*+\varepsilon,v^*).
\]
Then
\begin{equation}\label{eq:duality}
 \lim_{\varepsilon\downarrow0}
 \kappa^-_\varepsilon
 \log\frac{1}{F^+_\varepsilon}
 =2\pi\log m.
\end{equation}
\end{cor1}

We now return to the generalized DR model.
Since $\alpha/u^*=p/p_c$ and the two free energies differ only
by a multiplicative constant independent of $p$,
the duality relation~\eqref{eq:duality} takes the form
\[
 \lim_{\delta\downarrow0}
 \kappa(p_c-\delta)
 \log\frac{1}{F(p_c+\delta)}
 =2\pi\log m.
\]
Thus, within these two families, the product of the leading
constants in the DR conjecture and its dual depends only
on the mean offspring number.

The remainder of the paper is organized as follows.
In Section~\ref{sec:prelim}, we derive the third-order expansion
of the critical curve.
In Section~\ref{sec:subproof}, we prove Theorems~\ref{thm:sub},
\ref{thm:recurrence} and~\ref{thm:certificate}.
In Section~\ref{sec:transmission}, we show that the minimum of
$u_n^{\varepsilon+}$ along the supercritical orbit is asymptotic to
$c_E(v^*)\varepsilon$ as $\varepsilon\downarrow0$.
Finally, in Section~\ref{sec:bottleneck}, we estimate the escape time
to obtain the free energy asymptotics in Theorem~\ref{thm:super}
and deduce the duality relation in Corollary~\ref{cor:duality}.

\section{Preliminaries}\label{sec:prelim}
\setcounter{equation}{0}

Since $v_n\geq v_0$, the orbit depends only on the values of $\Psi$ on $[v_0,\infty)$.
The restriction of $\Psi$ to this interval admits an extension to $\mathbb R$
satisfying assumption (A) of~\cite{AHM}.
Condition~\eqref{hyp:T} is condition (B) of~\cite{AHM}.
Thus the results of~\cite{AHM} apply to the recursion on $I$.

By~\cite[Theorem 1.1 and Proposition 4.1]{AHM}, the critical curve $h$
is non-increasing and Lipschitz.
Along the critical curve, $u_n\sim2/n^2$ and $v_n\sim-2/n$ as $n\to\infty$~\cite[Theorem 1.4]{AHM}.

Recall the definitions of $V$ and $E$ in~\eqref{eq:VE}.
Set $\psi(v):=1-\Psi(v)$.
Since $V'=\Psi-1$, every orbit satisfies
\beqa\label{eq:energy}
\begin{aligned}
E(u_{n+1},v_{n+1})-E(u_n,v_n)
&=u_n[\Psi(v_{n+1})-1]-\int_{v_n}^{v_{n+1}}[\Psi(s)-1]\d s\\
&=\int_{v_n}^{v_{n+1}}[\Psi(v_{n+1})-\Psi(s)]\d s\ge0.
\end{aligned}
\eeqa
It follows from~\eqref{eq:energy} that $E$ is non-decreasing
along each orbit. Moreover, by the mean value theorem,
\[
0\leq E(u_{n+1},v_{n+1})-E(u_n,v_n)
\leq \frac{u_n^2}{2}
\sup_{s\in[v_n,v_{n+1}]}\Psi'(s).
\]
Thus, the variation of $E$ in one step is at most quadratic
in $u_n$ near the origin.

For each fixed $v\in(a,0)$, we have
\[
E(u,v)-E(h(v),v)=u-h(v).
\]
Furthermore, by~\eqref{hyp:H}, as $v\uparrow0$,
\beqa\label{eq:Vlocal}
V(v)=\frac{v^2}{2}+\frac{\Psi''(0)}{6}v^3+o(|v|^3).
\eeqa
Since $h(v)\sim v^2/2$ as $v\uparrow0$, we have
\[
E(h(v),v)=h(v)-V(v)=o(v^2).
\]

To derive two-sided bounds for the critical curve $h$,
we introduce an auxiliary function $K$ which,
unlike $E$, is non-increasing along orbits.

For $u>0$ and $v>a$, let $v'=v+u$ and $u'=u\Psi(v')$.
Set
\begin{equation}\label{eq:R}
\begin{aligned}
 R(u,v)&:=\int_v^{v+u}[\Psi(v+u)-\Psi(s)]\d s,\\
 K(u,v)&:=E(u,v)+u\psi(v)=u[2-\Psi(v)]-V(v).
\end{aligned}
\end{equation}
It follows from~\eqref{eq:energy} that
\beqlb\label{eq:Edrift}
 E(u',v')-E(u,v)=R(u,v)\geq0.
\eeqlb
On the other hand, a direct calculation gives
\begin{equation}\label{eq:Kdrift}
\begin{aligned}
 K(u',v')-K(u,v)
 &=u\Psi(v')[2-\Psi(v')]-u[2-\Psi(v)]
   -\int_v^{v'}[\Psi(s)-1]\d s\\
 &=-\int_v^{v'}[\Psi(s)-\Psi(v)]\d s
   -u[1-\Psi(v')]^2\leq0,
\end{aligned}
\end{equation}
where the last inequality follows from the monotonicity of $\Psi$.
Thus, along each orbit, $E$ is non-decreasing and $K$ is non-increasing.

Let $J_0\subset I$ be a fixed compact interval containing $[v,v+u]$ and write
$M_1:=\sup_{J_0}|\Psi'|$ and $M_2:=\sup_{J_0}|\Psi''|$.
By the mean value theorem,
$0\le\Psi(v+u)-\Psi(s)\le M_1(v+u-s)$. Integrating gives
\beqlb\label{eq:Rbound}
0\le R(u,v) \le\frac{M_1}{2}u^2.
\eeqlb
Writing $R$ as
\[
 R(u,v)=u\Psi(v+u)-\int_v^{v+u}\Psi(s)\d s,
\]
and differentiating in $u$ and $v$ gives
\begin{align}
 R_u(u,v)&=u\Psi'(v+u)\ge0,\label{eq:Ra}\\
 R_v(u,v)&=u\Psi'(v+u)-\Psi(v+u)+\Psi(v).\label{eq:Rb}
\end{align}
Moreover,
\[
 R_v(u,v)=\int_v^{v+u}[\Psi'(v+u)-\Psi'(s)]\d s,
\]
hence
\beqlb\label{eq:Rbbound}
 |R_v(u,v)|\le M_2\int_v^{v+u}(v+u-s)\d s
 =\frac{M_2}{2}u^2.
\eeqlb
The second partial derivatives are
\beqlb\label{eq:Rsecond}
\begin{aligned}
 R_{uu}&=\Psi'(v+u)+u\Psi''(v+u),\\
 R_{uv}&=u\Psi''(v+u),\\
 R_{vv}&=u\Psi''(v+u)-\Psi'(v+u)+\Psi'(v).
\end{aligned}
\eeqlb
In particular
\[
|R_{vv}|\le uM_2+|\Psi'(v+u)-\Psi'(v)|\le2M_2u.
\]
Therefore, when $[v,v+u]\subset J_0$,
$R_{uu}=O(1)$, $R_{uv}=O(u)$ and $R_{vv}=O(u)$, with constants depending only on $J_0$ and $\Psi$.

\begin{lem1}\label{lem:critical}
For every $v\in(a,0)$, the critical curve $h$ satisfies
\begin{equation}\label{eq:hbracket}
 \frac{V(v)}{2-\Psi(v)}<h(v)<V(v).
\end{equation}
Moreover, as $v\uparrow0$,
\begin{equation}\label{eq:hlead}
 h(v)=\frac{v^2}{2}+O(|v|^3),\quad V(v)-h(v)=O(|v|^3).
\end{equation}
\end{lem1}
\bproof
Fix $v\in(a,0)$. Let $(u_n^*,v_n^*)_{n\geq0}$ denote the critical orbit
starting from $(h(v),v)$.
Write $E_n^*:=E(u_n^*,v_n^*)$ and $K_n^*:=K(u_n^*,v_n^*)$.
Since $u_n^*\downarrow0$ and $v_n^*\uparrow0$, both $E_n^*$ and $K_n^*$ tend to zero.

By~\eqref{eq:Edrift}, $E_n^*$ is non-decreasing.
Since $\Psi'(0)=1$, there exists $\delta>0$ such that $\Psi'\geq1/2$ on $[-\delta,0]$.
For all sufficiently large $n$, $[v_n^*,v_{n+1}^*]\subset[-\delta,0]$, so
\[
 E_{n+1}^*-E_n^*
 \geq\frac12\int_{v_n^*}^{v_{n+1}^*}(v_{n+1}^*-s)\d s
 =\frac14(u_n^*)^2>0.
\]
It follows that $E_0^*<0$. 
Moreover, the monotonicity of $\Psi$ and the strict increase of $\Psi$ near zero
imply that $\Psi(x)<1$ for every $x\in(a,0)$.
Since $v_{n+1}^*<0$, we obtain from~\eqref{eq:Kdrift} that
\[
 K_{n+1}^*-K_n^*\leq-u_n^*[1-\Psi(v_{n+1}^*)]^2<0.
\]
Hence $K_0^*>0$. Evaluating both functions at the initial point gives
\[
 h(v)-V(v)=E_0^*<0<K_0^*=h(v)[2-\Psi(v)]-V(v),
\]
which proves~\eqref{eq:hbracket}.

Finally, $\psi(v)=O(|v|)$ as $v\uparrow0$ by~\eqref{hyp:H}.
Since $2-\Psi(v)=1+\psi(v)$, it follows from~\eqref{eq:hbracket} and~\eqref{eq:Vlocal} that
\[
 0<V(v)-h(v)<\frac{V(v)\psi(v)}{1+\psi(v)}=O(|v|^3).
\]
Together with $V(v)=v^2/2+O(|v|^3)$, this gives~\eqref{eq:hlead}.
\eproof

We now sharpen the asymptotic $h(v)\sim v^2/2$ obtained in~\cite{AHM}.
To determine the cubic term in~\eqref{eq:hlead}, we sum the energy increments along the critical orbit.
\begin{thm1}\label{thm:hcubic}
Under \eqref{hyp:H}, as $v\uparrow0$,
\[
 h(v)=\frac{v^2}{2}
 +\left(\frac{\Psi''(0)}{6}+\frac1{12}\right)v^3
 +o(|v|^3).
\]
\end{thm1}
The proof also gives the sharper remainder estimate
\[
 V(v)-h(v)=\frac{|v|^3}{12}+O(v^4),\quad v\uparrow0.
\]

\medskip\noindent\textit{Proof of Theorem~\ref{thm:hcubic}.~}
We use the notation of the proof of Lemma~\ref{lem:critical}.
Summing~\eqref{eq:Edrift} and using $E(u_n^*,v_n^*)\to0$, we obtain
\[
 V(v)-h(v)=\sum_{n\geq0}R(u_n^*,v_n^*).
\]
Since $h$ is non-increasing, $u_n^*=h(v_n^*)$ and $v_{n+1}^*-v_n^*=u_n^*$, we have
\[
 u_n^*u_{n+1}^*\leq\int_{v_n^*}^{v_{n+1}^*}h(t)\d t\leq(u_n^*)^2.
\]
Summing over $n$ and using~\eqref{eq:hlead} gives
\[
\begin{aligned}
 0\leq\sum_{n\geq0}(u_n^*)^2-\int_v^0h(t)\d t
 &\leq\sum_{n\geq0}u_n^*(u_n^*-u_{n+1}^*)\\
 &\leq h(v)\sum_{n\geq0}(u_n^*-u_{n+1}^*)=h(v)^2=O(v^4).
\end{aligned}
\]
Integrating the expansion of $h$ in~\eqref{eq:hlead}, we therefore obtain
\[
 \sum_{n\geq0}(u_n^*)^2=-\frac{v^3}{6}+O(v^4).
\]
Fix $\delta>0$ such that $J_0=[-\delta,0]\subset I$ and let
$M_2=\sup_{J_0}|\Psi''|$. For $-\delta<v<0$, the mean value theorem gives
\[
 |\Psi'(t)-1|=|\Psi'(t)-\Psi'(0)|
 \leq M_2|t|\leq M_2|v|,\quad t\in[v,0].
\]
Since $[v_n^*,v_{n+1}^*]\subset[v,0]$ for every $n\geq0$, it follows from~\eqref{eq:R} that
\[
\begin{aligned}
 \left|R(u_n^*,v_n^*)-\frac{(u_n^*)^2}{2}\right|
 &=\left|\int_{v_n^*}^{v_{n+1}^*}
 \int_s^{v_{n+1}^*}[\Psi'(t)-1]\d t\d s\right|\\
 &\leq\frac{M_2}{2}|v|(u_n^*)^2.
\end{aligned}
\]
Summing these bounds and using $\sum_{n\geq0}(u_n^*)^2=O(|v|^3)$ gives
\[
 \left|V(v)-h(v)-\frac12\sum_{n\geq0}(u_n^*)^2\right|
 \leq\frac{M_2}{2}|v|\sum_{n\geq0}(u_n^*)^2=O(v^4).
\]
Substituting the expansion of the sum yields
\[
 V(v)-h(v)=\frac12\left(-\frac{v^3}{6}+O(v^4)\right)+O(v^4)
 =-\frac{v^3}{12}+O(v^4).
\]
Combining this with~\eqref{eq:Vlocal} completes the proof.
\qed

\section{The subcritical response}\label{sec:subproof}
\setcounter{equation}{0}

Fix $v^*\in(a,0)$ and let $u^*=h(v^*)$.
Let $(u_n^*,v_n^*)_{n\geq0}$ denote the critical orbit starting from $(u^*,v^*)$.
For $\alpha>0$, let $(u_n^\alpha,v_n^\alpha)_{n\geq0}$ denote the orbit
starting from $(\alpha,v^*)$.

\subsection{Differentiability of finite iterates and first-order variations}

Define the one-step map
\[
 T(u,v):=\bigl(u\Psi(v+u), v+u\bigr),\quad(u,v)\in(0,\infty)\times I.
\]
Since $\Psi\in C^2(I)$, $T$ is a $C^2$ map from $(0,\infty)\times I$ into itself.
For each fixed $n\geq0$, the map
\[
 \alpha\longmapsto(u_n^\alpha,v_n^\alpha)=T^n(\alpha,v^*)
\]
is a composition of finitely many $C^2$ maps, hence is $C^2$ on a two-sided neighborhood of $u^*$. We can therefore define
\[
 G_n(\alpha):=E(u_n^\alpha,v_n^\alpha),\quad
 p_n(\alpha):=\partial_\alpha u_n^\alpha,\quad
 q_n(\alpha):=\partial_\alpha v_n^\alpha,
\]
with $(p_0,q_0)=(1,0)$. Since $\alpha$ ranges over a two-sided neighborhood of $u^*$, the left and right derivatives of $G_n$ at $u^*$ exist and are equal.
Applying the chain rule to the recursion gives
\begin{equation}\label{eq:firstvar}
 \left\{
 \begin{aligned}
 q_{n+1}&=q_n+p_n,\\
 p_{n+1}&=\Psi(v_{n+1}^\alpha)p_n
       +u_n^\alpha\Psi'(v_{n+1}^\alpha)q_{n+1}.
 \end{aligned}
 \right.
\end{equation}
Since $\Psi>0$, $\Psi'\ge0$ and $u_n^\alpha>0$, induction on $n$ gives $p_n>0$ and $q_n\ge0$.
Since $V'=-\psi$,
\begin{equation}\label{eq:eta}
 \eta_n(\alpha):=G_n'(\alpha)
 =p_n+\psi(v_n^\alpha)q_n.
\end{equation}
When there is no ambiguity, we omit the dependence of $p_n$, $q_n$
and $\eta_n$ on $\alpha$.

\begin{lem1}\label{lem:etacontrol}
Let $I_0=[u^*/2,u^*]$. There exists $C>0$ such that
for all $\alpha\in I_0$ and $n\geq0$,
\begin{equation}\label{eq:etacontrol}
\begin{aligned}
 0<p_n&\leq\eta_n,\quad 0<u_n^\alpha\leq\frac{C}{(n+1)^2},\\[3pt]
 0\leq q_n&\leq\frac{\eta_n}{\psi(v_n^\alpha)}
 \leq C(n+1)\eta_n.
\end{aligned}
\end{equation}
Moreover,
\begin{equation}\label{eq:etarel}
 -\frac{C\eta_n}{(n+1)^3}
 \leq\eta_{n+1}-\eta_n\leq\frac{C\eta_n}{(n+1)^2}.
\end{equation}
\end{lem1}
\bproof
Fix $\alpha\in I_0$. Since $\alpha\leq u^*$, the monotonicity of $T$ gives
\[
 0<u_n^\alpha\leq u_n^*,\quad v^*\leq v_n^\alpha\leq v_n^*<0.
\]
By~\cite[Theorem 1.4]{AHM}, $u_n^*\sim2/n^2$ and $v_n^*\sim-2/n$.
Since $\psi(x)=-x+O(x^2)$ as $x\uparrow0$, we have $\psi(v_n^*)\sim2/n$.
Adjusting the constants to cover the finitely many initial terms
and using the monotonicity of $\psi$, we obtain
\[
 u_n^\alpha\leq u_n^*\leq\frac{C_0}{(n+1)^2},\quad
 \psi(v_n^\alpha)\geq\psi(v_n^*)\geq\frac{c_0}{n+1}
\]
for some $c_0,C_0>0$ independent of $\alpha$ and $n$.
Since $p_n>0$ and $q_n\geq0$,~\eqref{eq:eta} gives
$\eta_n=p_n+\psi(v_n^\alpha)q_n\geq p_n>0$. Hence
\[
 0\leq q_n\leq\frac{\eta_n}{\psi(v_n^\alpha)}
 \leq\frac{\eta_n}{\psi(v_n^*)}\leq\frac{n+1}{c_0}\eta_n,
\]
which proves~\eqref{eq:etacontrol}.

To prove~\eqref{eq:etarel}, differentiate the energy identity
$G_{n+1}(\alpha)-G_n(\alpha)=R(u_n^\alpha,v_n^\alpha)$
with respect to $\alpha$. This gives
\begin{equation}\label{eq:sub-eta-increment}
 \eta_{n+1}-\eta_n=R_u(u_n^\alpha,v_n^\alpha)p_n+R_v(u_n^\alpha,v_n^\alpha)q_n.
\end{equation}
Since $[v_n^\alpha,v_{n+1}^\alpha]\subset[v^*,0]$,
\eqref{eq:Ra} and~\eqref{eq:Rbbound} yield
\[
 0\leq R_u\leq Cu_n^\alpha,\quad |R_v|\leq C(u_n^\alpha)^2.
\]
Combining these bounds with~\eqref{eq:etacontrol}, we obtain
\[
 0\leq R_up_n\leq\frac{C\eta_n}{(n+1)^2},\quad
 |R_vq_n|\leq\frac{C\eta_n}{(n+1)^3}.
\]
Only the second term in~\eqref{eq:sub-eta-increment} can be negative,
which gives~\eqref{eq:etarel}.
\eproof

\begin{pro1}\label{prop:etabounded}
There exist constants $c_0,C>0$ and a continuous function
$c:I_0\to(0,\infty)$ such that, for all $\alpha\in I_0$ and $n\geq0$,
\begin{equation}\label{eq:etabounded}
 c_0\leq\eta_n(\alpha)\leq C
\end{equation}
and
\begin{equation}\label{eq:etatail}
 |\eta_n(\alpha)-c(\alpha)|\leq\frac{C}{n+1}.
\end{equation}
\end{pro1}
\bproof
By~\eqref{eq:etacontrol} and~\eqref{eq:etarel}, $\eta_n(\alpha)>0$ and,
for some $n_0\geq1$ independent of $\alpha$,
\[
 \left|\frac{\eta_{n+1}(\alpha)}{\eta_n(\alpha)}-1\right|
 \leq\frac{C}{(n+1)^2}\leq\frac12,\quad n\geq n_0.
\]
Since $|\log(1+x)|\leq2|x|$ for $|x|\leq1/2$, we obtain
\[
 |\log\eta_{n+1}(\alpha)-\log\eta_n(\alpha)|
 \leq\frac{C}{(n+1)^2}.
\]
For $m>n\geq n_0$, summing these bounds gives
\[
 \sup_{\alpha\in I_0}|\log\eta_m(\alpha)-\log\eta_n(\alpha)|
 \leq C\sum_{j=n}^{m-1}\frac1{(j+1)^2}\leq\frac{C}{n+1}.
\]
Thus $\log\eta_n$ converges uniformly on $I_0$ to a continuous function $\ell$.
Letting $m\to\infty$ and enlarging $C$ to cover the finitely many $n<n_0$
by continuity on the compact interval $I_0$, we obtain
\[
 \sup_{\alpha\in I_0}|\log\eta_n(\alpha)-\ell(\alpha)|
 \leq\frac{C}{n+1},\quad n\geq0.
\]
Since $\ell$ is bounded, the functions $\log\eta_n$ are uniformly bounded,
which gives~\eqref{eq:etabounded}. Set $c(\alpha):=e^{\ell(\alpha)}$.
By the mean value theorem,
\[
 |\eta_n(\alpha)-c(\alpha)|
 \leq C|\log\eta_n(\alpha)-\ell(\alpha)|
 \leq\frac{C}{n+1},
\]
which proves~\eqref{eq:etatail}.
\eproof

Combining~\eqref{eq:etacontrol} with~\eqref{eq:etabounded}, we obtain
\begin{equation}\label{eq:sub-first-state-bounds}
 0<p_n(\alpha)\leq C,\quad
 0\leq q_n(\alpha)\leq C(n+1),
 \quad \alpha\in I_0,\ n\geq0.
\end{equation}

\subsection{Second-order variations}

Since the iterates are $C^2$ for fixed $n$, we can define
\[
 P_n=\partial_\alpha^2u_n^\alpha,\quad
 Q_n=\partial_\alpha^2v_n^\alpha,
 \quad(P_0,Q_0)=(0,0).
\]
Differentiating \eqref{eq:firstvar} once more gives
\begin{equation}\label{eq:secondvar}
 \left\{
 \begin{aligned}
 Q_{n+1}&=Q_n+P_n,\\
 P_{n+1}&=(\Psi+u_n^\alpha\Psi')P_n
       +u_n^\alpha\Psi'Q_n
       +2\Psi'p_nq_{n+1}
       +u_n^\alpha\Psi''q_{n+1}^2.
 \end{aligned}
 \right.
\end{equation}
Here $\Psi,\Psi',\Psi''$ are evaluated at $v_{n+1}^\alpha$.

\begin{lem1}\label{lem:PQgrowth}
There exists $C>0$ such that for every $n\geq0$,
\begin{equation}\label{eq:PQbounds}
 \sup_{\alpha\in I_0}|P_n(\alpha)|\leq C(n+1)^2,\quad
 \sup_{\alpha\in I_0}|Q_n(\alpha)|\leq C(n+1)^3.
\end{equation}
\end{lem1}
\bproof
We use the same weight as in the first variation of the energy. Set
\[
 \begin{aligned} B_n&:=|P_n|+\psi(v_n^\alpha)|Q_n|,\\
 H_n&:=2\Psi'(v_{n+1}^\alpha)p_nq_{n+1}+u_n^\alpha\Psi''(v_{n+1}^\alpha)q_{n+1}^2.\end{aligned}
\]
By~\eqref{eq:etacontrol} and~\eqref{eq:sub-first-state-bounds},
\[
 |H_n|\leq C\bigl((n+1)+(n+1)^{-2}(n+1)^2\bigr)\leq C(n+1).
\]
The coefficients of $P_n$ and $Q_n$ in~\eqref{eq:secondvar} are non-negative.
Taking absolute values and using $\Psi(v_{n+1}^\alpha)+\psi(v_{n+1}^\alpha)=1$ gives
\[
\begin{aligned}
 B_{n+1}
 &\leq (1+u_n^\alpha\Psi'(v_{n+1}^\alpha))|P_n|
 +\bigl(\psi(v_{n+1}^\alpha)+u_n^\alpha\Psi'(v_{n+1}^\alpha)\bigr)|Q_n|+|H_n|\\
 &= B_n+R_u|P_n|+R_v|Q_n|+|H_n|,
\end{aligned}
\]
where the last equality follows from~\eqref{eq:Ra} and~\eqref{eq:Rb},
with $R_u,R_v$ evaluated at $(u_n^\alpha,v_n^\alpha)$.
By Lemma~\ref{lem:etacontrol},
\[
 |P_n|\leq B_n,\quad
 |Q_n|\leq B_n/\psi(v_n^\alpha)\leq C(n+1)B_n.
\]
By~\eqref{eq:Ra}, \eqref{eq:Rbbound} and~\eqref{eq:etacontrol},
uniformly in $\alpha\in I_0$,
\[
 0\leq R_u\leq Cu_n^\alpha\leq\frac{C}{(n+1)^2},
 \quad
 |R_v|\leq C(u_n^\alpha)^2\leq\frac{C}{(n+1)^4}.
\]
Combining these estimates with the bounds on $P_n$, $Q_n$ and $H_n$ gives
\[
\begin{aligned}
 B_{n+1}
 &\leq B_n+\frac{CB_n}{(n+1)^2}+\frac{CB_n}{(n+1)^3}+C(n+1)\\
 &\leq\left(1+\frac{C}{(n+1)^2}\right)B_n+C(n+1).
\end{aligned}
\]
Iterating from $B_0=0$ and using $1+x\leq e^x$, we obtain
\[
\begin{aligned}
 B_n
 &\leq C\sum_{j=0}^{n-1}(j+1)
 \prod_{k=j+1}^{n-1}\left(1+\frac{C}{(k+1)^2}\right)\\
 &\leq C\exp\left(C\sum_{k=1}^{\infty}k^{-2}\right)
 \sum_{j=0}^{n-1}(j+1)\leq C(n+1)^2.
\end{aligned}
\]
Here the exponential factor is finite since
$\sum_{k=1}^{\infty}k^{-2}=\pi^2/6$.
The bounds on $|P_n|$ and $|Q_n|$ now give~\eqref{eq:PQbounds}.
\eproof

\subsection{H\"older continuity of the limiting first variation}

\begin{lem1}\label{lem:zetagrowth}
There exists $C>0$ such that for all $n\geq0$,
\begin{equation}\label{eq:zeta}
 \sup_{\alpha\in I_0}|G_n''(\alpha)|\le C(n+1).
\end{equation}
\end{lem1}
\bproof
Let $\zeta_n(\alpha)=G_n''(\alpha)$. Differentiating the finite-step identity
$G_{n+1}-G_n=R(u_n^\alpha,v_n^\alpha)$ twice in the parameter gives
\begin{equation}\label{eq:zetainc}
 \zeta_{n+1}-\zeta_n
 =R_uP_n+R_vQ_n+R_{uu}p_n^2
   +2R_{uv}p_nq_n+R_{vv}q_n^2.
\end{equation}
All partial derivatives are evaluated at $(u_n^\alpha,v_n^\alpha)$. 
With $t=n+1$, the bounds in~\eqref{eq:Ra}, \eqref{eq:Rbbound}, \eqref{eq:Rsecond} and~\eqref{eq:etacontrol} give
\[
 |R_u|\le Ct^{-2},\quad |R_v|\le Ct^{-4},\quad
 |R_{uu}|\le C,\quad |R_{uv}|\le Ct^{-2},\quad
 |R_{vv}|\le Ct^{-2}.
\]
By \eqref{eq:PQbounds} and \eqref{eq:sub-first-state-bounds}, term-by-term estimation gives
\[
 |R_uP_n|,\ |R_vQ_n|,\ |R_{uu}p_n^2|,\ |2R_{uv}p_nq_n|,\ |R_{vv}q_n^2|\le C.
\]
These bounds are uniform in $\alpha\in I_0$. Since $G_0(\alpha)=\alpha-V(v^*)$, we have $\zeta_0=0$. Summing \eqref{eq:zetainc} gives \eqref{eq:zeta}.
\eproof

By~\eqref{eq:eta} and~\eqref{eq:etatail}, for every $\alpha\in I_0$,
\[
 c(\alpha)=\lim_{n\to\infty}\eta_n(\alpha)
 =\lim_{n\to\infty}G_n'(\alpha).
\]

\begin{pro1}\label{prop:cholder}
There exists $C>0$ such that
\begin{equation}\label{eq:cholder}
 |c(\alpha)-c(\beta)|\le C|\alpha-\beta|^{1/2},
 \quad \alpha,\beta\in I_0.
\end{equation}
\end{pro1}
\bproof
By \eqref{eq:etatail}, for $\alpha,\beta\in I_0$ and any $N\ge0$,
\[
 \begin{aligned}
 |c(\alpha)-c(\beta)|
 &\le |c(\alpha)-\eta_N(\alpha)|
       +|\eta_N(\alpha)-\eta_N(\beta)|
       +|\eta_N(\beta)-c(\beta)|\\
 &\le\frac{2C}{N+1}+C(N+1)|\alpha-\beta|.
 \end{aligned}
\]
The second term uses $\eta_N'=G_N''$, the mean value theorem and \eqref{eq:zeta}.
For $\alpha\ne\beta$, let $r=|\alpha-\beta|$ and choose
$N+1=\lceil r^{-1/2}\rceil$. Since $r\leq |I_0|=u^*/2$, we have
\[
 r^{-1/2}\leq N+1\leq r^{-1/2}+1
 \leq \bigl(1+\sqrt{u^*/2}\bigr)r^{-1/2}.
\]
Substituting these bounds into the preceding estimate gives
\[
 |c(\alpha)-c(\beta)|\leq C r^{1/2}=C|\alpha-\beta|^{1/2}.
\]
For $\alpha=\beta$ the inequality is immediate.
\eproof

\subsection{Identification of the limiting energy and the square-root response}
\medskip\noindent\textit{Proof of Theorem~\ref{thm:sub}.~} 
For $\alpha\in I_0$, integrating $G_n'=\eta_n$ from $\alpha$ to $u^*$ gives
\[
 G_n(\alpha)=G_n(u^*)-\int_\alpha^{u^*}\eta_n(s)\d s.
\]
The critical orbit tends to the origin, hence $G_n(u^*)\to0$. 
By~\eqref{eq:etatail},
\[
\begin{aligned}
 \sup_{\alpha\in I_0}
 \left|G_n(\alpha)+\int_\alpha^{u^*}c(s)\d s\right|
 &\le |G_n(u^*)|
 +|I_0|\sup_{s\in I_0}|\eta_n(s)-c(s)|\\
 &\le |G_n(u^*)|+|I_0|\frac{C}{n+1}
 \longrightarrow0.
\end{aligned}
\]
On the other hand, for every $\alpha\in I_0$,
\[
 G_n(\alpha)=u_n^\alpha-V(v_n^\alpha)
 \longrightarrow -V(v_\infty(\alpha))=G(\alpha).
\]
Consequently,
\begin{equation}\label{eq:Gintegral}
 G(\alpha)=-\int_\alpha^{u^*}c(s)\d s.
\end{equation}

Since $c$ is continuous, 
differentiating~\eqref{eq:Gintegral} with respect to $\alpha$ gives $G'(\alpha)=c(\alpha)$, 
where $G'(u^*)$ denotes the left derivative. 
By~\eqref{eq:cholder}, $G'$ is H\"older continuous of order $1/2$ on $I_0$.
Moreover, letting $n\to\infty$ in~\eqref{eq:etabounded}
and using~\eqref{eq:etatail}, we obtain
\[
 0<c_0\leq G'(\alpha)=c(\alpha)\leq C,\quad \alpha\in I_0.
\]
Taking $\varepsilon_0=u^*/4$ gives $I_1=[3u^*/4,u^*]\subset I_0=[u^*/2,u^*]$
and proves~\eqref{eq:Gregular}. In particular,
\begin{equation}\label{eq:cEformula}
 c_E(v^*)=G'(u^*)=c(u^*)
 =\lim_{n\to\infty}
 \bigl[p_n(u^*)+\psi(v_n^*)q_n(u^*)\bigr]\in(0,\infty).
\end{equation}
By \eqref{eq:etatail}, the error for finite $n$ is $O((n+1)^{-1})$.

Now take $0<\varepsilon\le\varepsilon_0$ and write $v_\infty^{\varepsilon-}=v_\infty(u^*-\varepsilon)$.
By \eqref{eq:Gintegral},
\[
 V(v_\infty^{\varepsilon-})
 =\int_{u^*-\varepsilon}^{u^*}c(s)\d s.
\]
By \eqref{eq:cholder},
\[
 \left|V(v_\infty^{\varepsilon-})-{c_E}(v^*)\varepsilon\right|
 \le C\int_{u^*-\varepsilon}^{u^*}(u^*-s)^{1/2}\d s
 =\frac{2C}{3}\varepsilon^{3/2}.
\]
This proves the first identity in \eqref{eq:submain}.
Since $v_\infty^{\varepsilon-}\in[v^*,0]$ and $V$ is continuous
with its only zero on this interval at the origin,
$V(v_\infty^{\varepsilon-})\to0$ implies $v_\infty^{\varepsilon-}\to0$.
By~\eqref{eq:Vlocal} and the first identity in~\eqref{eq:submain},
\[
 \frac12(v_\infty^{\varepsilon-})^2
 \sim V(v_\infty^{\varepsilon-})
 \sim c_E(v^*)\varepsilon.
\]
In particular, $|v_\infty^{\varepsilon-}|=O(\sqrt\varepsilon)$.
Using~\eqref{eq:Vlocal} once more, we obtain
\[
\begin{aligned}
 (v_\infty^{\varepsilon-})^2
 &=2V(v_\infty^{\varepsilon-})
   +O\bigl(|v_\infty^{\varepsilon-}|^3\bigr)=2c_E(v^*)\varepsilon+O(\varepsilon^{3/2}).
\end{aligned}
\]
Using $v_\infty^{\varepsilon-}<0$ and the difference of squares,
\[
 \left|(-v_\infty^{\varepsilon-})-\sqrt{2{c_E}(v^*)\varepsilon}\right|
 =\frac{\left|(v_\infty^{\varepsilon-})^2-2{c_E}(v^*)\varepsilon\right|}
 {(-v_\infty^{\varepsilon-})+\sqrt{2{c_E}(v^*)\varepsilon}}
 =O(\varepsilon).
\]
Hence the second identity in \eqref{eq:submain} also holds.

Since $V'(v)=-\psi(v)<0$ for $v\in(a,0)$,
the restriction of $V$ to $(a,0)$ has a $C^1$ inverse on its image.
For $\alpha\in I_0$ with $\alpha<u^*$, we have $v_\infty(\alpha)\in(a,0)$,
so the identity $G(\alpha)=-V(v_\infty(\alpha))$ gives
\[
 v_\infty(\alpha)=V^{-1}(-G(\alpha)).
\]
Every $\alpha\in I_1$ with $\alpha<u^*$ lies in the interior of $I_0$.
Differentiating at such an $\alpha$ and using $G'=c$, we obtain
\begin{equation}\label{eq:sub-ell-inverse}
 v_\infty'(\alpha)=\frac{c(\alpha)}{\psi(v_\infty(\alpha))}>0.
\end{equation}
Let $\alpha=u^*-\varepsilon$. 
By~\eqref{eq:cholder} and~\eqref{eq:cEformula},
\[
 c(u^*-\varepsilon)=c_E(v^*)+O(\sqrt\varepsilon).
\]
Since $\psi(v)=1-\Psi(v)=-v+O(v^2)$ as $v\to0$,
it follows from~\eqref{eq:submain} that
\[
\begin{aligned}
 \psi(v_\infty^{\varepsilon-})
 &=-v_\infty^{\varepsilon-}
   +O\bigl((v_\infty^{\varepsilon-})^2\bigr)=\sqrt{2c_E(v^*)\varepsilon}+O(\varepsilon).
\end{aligned}
\]
Since ${c_E}(v^*)>0$, 
the denominator can be written as $\sqrt{2{c_E}(v^*)\varepsilon}\,[1+O(\sqrt\varepsilon)]$. Substituting into \eqref{eq:sub-ell-inverse} gives
\[
 v_\infty'(u^*-\varepsilon)
 =\frac{{c_E}(v^*)+O(\sqrt\varepsilon)}
 {\sqrt{2{c_E}(v^*)\varepsilon}\,[1+O(\sqrt\varepsilon)]}
 =\sqrt{\frac{{c_E}(v^*)}{2\varepsilon}}+O(1),
\]
which is \eqref{eq:ellprime}. This proves Theorem \ref{thm:sub}.
\qed

We now estimate the error made by replacing the limit in~\eqref{eq:cEformula} by the value at $n=N$.
The next theorem gives explicit bounds on $c_E(v^*)$ from a finite
segment of the critical orbit and its first variation.
\begin{thm1}\label{thm:certificate}
Under the assumptions of Theorem~\ref{thm:sub}, let
\[
 \eta_n=p_n+\psi(v_n^*)q_n,\quad
 p_n=\partial_\alpha u_n^\alpha|_{\alpha=u^*},\quad
 q_n=\partial_\alpha v_n^\alpha|_{\alpha=u^*}.
\]
For each integer $N\geq0$, set
\[
 r_N:=-v_N^*,\quad M_1:=\sup_{[v_N^*,0]}\Psi',\quad
 M_2:=\sup_{[v_N^*,0]}|\Psi''|,\quad
 t_N:=M_1r_N+\frac{M_2}{2}r_N^2.
\]
Whenever $t_N\leq1/2$, we have
\begin{equation}\label{eq:certificate}
 \eta_Ne^{-2t_N}\leq c_E(v^*)\leq\eta_Ne^{t_N}.
\end{equation}
In particular,
\[
 \frac{c_E(v^*)}{\eta_N}=1+O((N+1)^{-1}),\quad N\to\infty.
\]
\end{thm1}

\medskip\noindent\textit{Proof of Theorem~\ref{thm:certificate}.~} 
Fix $N\geq0$ and use the notation of the theorem.
Assume $t_N\le1/2$. Since $\psi$ is non-increasing and $v_n^*<0$,
\[
 V(v_n^*)=\int_{v_n^*}^{0}\psi(s)\d s
 \le(-v_n^*)\psi(v_n^*).
\]
The critical bracketing \eqref{eq:hbracket} therefore gives
\[
 u_n^*=h(v_n^*)<V(v_n^*)\le(-v_n^*)\psi(v_n^*),\quad
 \frac{u_n^*}{\psi(v_n^*)}\le -v_n^*.
\]
By~\eqref{eq:etacontrol} at $\alpha=u^*$, we have $p_n\leq\eta_n$ and
\[
 (u_n^*)^2q_n
 \leq u_n^*\frac{u_n^*}{\psi(v_n^*)}\eta_n
 \leq (-v_n^*)u_n^*\eta_n.
\]
Applying~\eqref{eq:Ra} and~\eqref{eq:Rbbound} to~\eqref{eq:sub-eta-increment}
at $\alpha=u^*$, we obtain, for $n\geq N$,
\[
\begin{aligned}
 |\eta_{n+1}-\eta_n|
 &\leq |R_u(u_n^*,v_n^*)|p_n+|R_v(u_n^*,v_n^*)|q_n\\
 &\leq M_1u_n^*p_n+\frac{M_2}{2}(u_n^*)^2q_n\\
 &\leq\left[M_1u_n^*+\frac{M_2}{2}(-v_n^*)u_n^*\right]\eta_n
 =:\theta_n\eta_n.
\end{aligned}
\]
Since the critical positions tend to zero, the displacement recursion gives the exact summation formula
\[
 \sum_{n=N}^{\infty}u_n^*
 =\lim_{L\to\infty}(v_{L+1}^*-v_N^*)=-v_N^*=r_N.
\]
Since $-v_n^*\le r_N$ for $n\ge N$,
\[
 \sum_{n=N}^{\infty}\theta_n
 \le M_1r_N+\frac{M_2}{2}r_N^2=t_N.
\]
Thus $0\leq\theta_n\leq t_N\leq1/2$ for every $n\geq N$. Multiplying
\[
 (1-\theta_n)\eta_n\le\eta_{n+1}\le(1+\theta_n)\eta_n
\]
step by step and using
\(
 1-x\ge e^{-2x},~1+x\le e^x,
\)
where the first inequality holds for $0\le x\le1/2$ and the second for $x\ge0$, we obtain for every $L>N$
\[
 \eta_N\exp\left(-2\sum_{n=N}^{L-1}\theta_n\right)
 \le\eta_L
 \le\eta_N\exp\left(\sum_{n=N}^{L-1}\theta_n\right).
\]
Letting $L\to\infty$ and using~\eqref{eq:cEformula} gives~\eqref{eq:certificate}.
Finally, by~\eqref{eq:etabounded} and~\eqref{eq:etatail} at $\alpha=u^*$,
\[
 \left|\frac{c_E(v^*)}{\eta_N}-1\right|
 =\frac{|c(u^*)-\eta_N|}{\eta_N}
 \leq\frac{C}{c_0(N+1)}.
\]
\qed

\subsection{The functional equation for the limiting energy derivative}

\noindent\textit{Proof of Theorem~\ref{thm:recurrence}.~}
We first extend the local regularity of $h$ to $(a,0)$.
By~\cite[Lemma 4.4]{AHM}, the map $f(x)=x+h(x)$, denoted by $g$ there,
is $C^1$ with Lipschitz derivative on $[-\delta,0]$ for some $\delta>0$.
Hence $h'=f'-1$ is Lipschitz there.

We show that if $h$ is $C^1$ near $f(x)$, then it is also $C^1$ near $x$.
By~\eqref{eq:inv}, for every $x\in(a,0)$,
\[
 x=f(x)-h(x)=f(x)-\frac{h(f(x))}{\Psi(f(x))}.
\]
Thus the function
\[
 L(y):=y-\frac{h(y)}{\Psi(y)},\quad y\in(a,0),
\]
satisfies $L(f(x))=x$.
Since $h$ is positive and non-increasing and $\Psi$ is positive
and non-decreasing, $h/\Psi$ is non-increasing.
Hence $L$ is strictly increasing and $f(x)=L^{-1}(x)$ for every $x\in(a,0)$.

Suppose that $h$ is $C^1$ near $f(x)$.
Then $L$ is $C^1$ there and
\[
 L'(y)=1-\frac{h'(y)}{\Psi(y)}
 +\frac{h(y)\Psi'(y)}{\Psi(y)^2}\geq1.
\]
By the inverse function theorem, $f$ is $C^1$ near $x$ with
\(
 f'(x)=L'(f(x))^{-1}>0.
\)
Consequently, $h$ is $C^1$ near $x$ since $h(y)=f(y)-y$.

Now fix $v^*\in(a,0)$. Since $v_n^*\uparrow0$, we can choose $N\geq1$
such that $v_N^*\in(-\delta,0)$, where $h$ is already known to be $C^1$.
As $v_{n+1}^*=f(v_n^*)$, we may apply the preceding argument
with $x=v_n^*$ successively for $n=N-1,\ldots,0$.
This shows that $h$ is $C^1$ near $v_0^*=v^*$ and $f'(v^*)>0$.
Since $v^*$ was arbitrary, $h$ is $C^1$ and $f'>0$ on $(a,0)$.
Differentiating~\eqref{eq:inv} now gives
\begin{equation}\label{eq:productinv}
 \bigl[h'(f(x))-h(x)\Psi'(f(x))\bigr]f'(x)
 =\Psi(f(x))h'(x).
\end{equation}

Near zero, the Lipschitz continuity of $h'$ gives
\[
 h(x+h(x))=h(x)+h'(x)h(x)+O(h(x)^2).
\]
Using~\eqref{eq:inv} and dividing by $h(x)>0$, we obtain
\[
 h'(x)=\Psi(x+h(x))-1+O(h(x))
      =\Psi(x)-1+O(h(x)).
\]
Since $V'=\Psi-1$ and $h(x)=O(x^2)$, this proves
\begin{equation}\label{eq:productslope}
 h'(x)-V'(x)=O(x^2),\quad x\uparrow0.
\end{equation}

Finally, along the critical orbit write $p_n=p_n(u^*)$, $q_n=q_n(u^*)$
and $\eta_n=\eta_n(u^*)$. Consider the first variation of the gap from the critical curve,
\[
 \xi_n:=\left.\partial_\alpha
 \bigl(u_n^\alpha-h(v_n^\alpha)\bigr)\right|_{\alpha=u^*}
 =p_n-h'(v_n^*)q_n.
\]
Since $v_{n+1}^*=f(v_n^*)$, the definition of $D$ and~\eqref{eq:productinv} give
$\Psi(v_{n+1}^*)=D(v_n^*)f'(v_n^*)$ and
$h(v_n^*)\Psi'(v_{n+1}^*)-h'(v_{n+1}^*)=-D(v_n^*)h'(v_n^*)$.
Using~\eqref{eq:firstvar} and $u_n^*=h(v_n^*)$, we obtain
\[
\begin{aligned}
 \xi_{n+1}
 &=\Psi(v_{n+1}^*)p_n+
 \bigl[h(v_n^*)\Psi'(v_{n+1}^*)-h'(v_{n+1}^*)\bigr]q_{n+1}\\
 &=D(v_n^*)\bigl[f'(v_n^*)p_n-h'(v_n^*)q_{n+1}\bigr].
\end{aligned}
\]
Substituting $q_{n+1}=p_n+q_n$ and using $f'=1+h'$, we get
\[
\begin{aligned}
 \xi_{n+1}
 &=D(v_n^*)\bigl[f'(v_n^*)p_n-h'(v_n^*)(p_n+q_n)\bigr]\\
 &=D(v_n^*)\bigl[p_n-h'(v_n^*)q_n\bigr]=D(v_n^*)\xi_n.
\end{aligned}
\]
Since $\xi_0=1$, we have $\xi_n=\prod_{j=0}^{n-1}D(v_j^*)$.
By~\eqref{eq:sub-first-state-bounds}, $q_n=O(n)$.
Since $v_n^*\sim-2/n$,~\eqref{eq:productslope} gives
$V'(v_n^*)-h'(v_n^*)=O(n^{-2})$.
Using $V'=-\psi$ and~\eqref{eq:eta}, we obtain
\[
 \xi_n-\eta_n
 =\bigl[V'(v_n^*)-h'(v_n^*)\bigr]q_n
 =O(n^{-1}).
\]
By Theorem~\ref{thm:certificate}, $\eta_n=c_E(v^*)+O(n^{-1})$. Hence
\[
 \xi_n=\prod_{j=0}^{n-1}D(v_j^*)
 =c_E(v^*)+O(n^{-1}),
\]
where the error is understood as $n\to\infty$.
Letting $n\to\infty$ and using $D(v_j^*)=\Psi(v_{j+1}^*)/(1+h'(v_j^*))$
proves~\eqref{eq:product}.
Since $v_0^*=v^*$ and $v_1^*=f(v^*)$, the product starting at $j=1$
is the corresponding product for the critical orbit starting at $f(v^*)$.
Taking the first factor out of~\eqref{eq:product} gives
\[
 c_E(v^*)=D(v^*)c_E(f(v^*)),
\]
which proves~\eqref{eq:cErecurrence}.
\qed

\section{The same coefficient in supercritical energy transfer}\label{sec:transmission}
\setcounter{equation}{0}

We assume~\eqref{hyp:H} and retain the notation of Section~\ref{sec:subproof}.
For $\varepsilon>0$, recall that $(u_n^{\varepsilon+},v_n^{\varepsilon+})_{n\geq0}$
denotes the supercritical orbit starting from $(u^*+\varepsilon,v^*)$.
We show that the coefficient $c_\star(v^*)$ in~\cite[Eq.~(5.2)]{AHM}
equals $c_E(v^*)$ by controlling the derivative of the energy
up to the last negative position.

The supercritical orbit reaches the non-negative half-line in finite time, so
\begin{equation}
N_\varepsilon:=\inf\{n\ge0:v_n^{\varepsilon+}\ge0\}<\infty,\quad
j_\varepsilon:=N_\varepsilon-1,\quad \rho_\varepsilon:=u_{j_\varepsilon}^{\varepsilon+}
\end{equation}
are well defined, and $v_{j_\varepsilon}^{\varepsilon+}<0\le v_{N_\varepsilon}^{\varepsilon+}$.
For $n+1\le j_\varepsilon$,
$u_{n+1}^{\varepsilon+}/u_n^{\varepsilon+}=\Psi(v_{n+1}^{\varepsilon+})<1$. For $n+1\ge N_\varepsilon$,
this ratio is at least $1$. Hence $u_{j_\varepsilon}^{\varepsilon+}$ is the minimum amplitude along the whole orbit.
If $v_{N_\varepsilon}^{\varepsilon+}=0$, then $u_{N_\varepsilon}^{\varepsilon+}=u_{j_\varepsilon}^{\varepsilon+}$, and the minimum is attained at both times.
For each fixed $n\geq0$, the continuity of $T^n$ gives
$v_n^{\varepsilon+}\to v_n^*<0$ as $\varepsilon\downarrow0$.
Thus $v_n^{\varepsilon+}<0$ for all sufficiently small $\varepsilon>0$.
Since $v_k^{\varepsilon+}$ is increasing in $k$, this implies $N_\varepsilon>n$.
As $n$ was arbitrary, $N_\varepsilon\to\infty$ as $\varepsilon\downarrow0$.

\begin{pro1}\label{prop:transmission}
As $\varepsilon\downarrow0$,
\begin{equation}\label{eq:rho}
 \frac{\rho_\varepsilon}{\varepsilon}\longrightarrow{c_E}(v^*),\quad
 v_{N_\varepsilon}^{\varepsilon+}=O(\varepsilon),\quad
 u_{N_\varepsilon}^{\varepsilon+}=\rho_\varepsilon+O(\varepsilon^2).
\end{equation}
In particular, there exist $c,C>0$ such that for sufficiently small $\varepsilon$,
$c\varepsilon\le\rho_\varepsilon\le C\varepsilon$.
\end{pro1}
\bproof
Write $j=j_\varepsilon$ and $N=N_\varepsilon$.
To estimate the minimum $\rho_\varepsilon=u_j^{\varepsilon+}$, we compare
the energies of the supercritical and critical orbits at the same time $j$.
By the definition of $G_j$,
\[
 \rho_\varepsilon
 =\bigl[G_j(u^*+\varepsilon)-G_j(u^*)\bigr]
  +G_j(u^*)+V(v_j^{\varepsilon+}).
\]
We will show that the energy difference contributes
$c_E(v^*)\varepsilon+o(\varepsilon)$, while the other two terms
are both $o(\varepsilon)$.

Since $G_j'=\eta_j$, it suffices to show that $\eta_j(\alpha)$
converges to $c_E(v^*)$ uniformly for $\alpha\in[u^*,u^*+\varepsilon]$.
Fix $\alpha\in[u^*,u^*+\varepsilon]$ and write $p_n$, $q_n$ and $\eta_n$
for the corresponding first variations.
By the monotonicity of $T$ and the definition of $j$,
\[
 v^*\leq v_n^*\leq v_n^\alpha\leq v_n^{\varepsilon+}<0,
 \quad 0\leq n\leq j.
\]
Since $p_n>0$ and $q_n\geq0$ by~\eqref{eq:firstvar},
it follows from~\eqref{eq:eta} that
\[
 p_n\leq\eta_n,\quad \psi(v_n^\alpha)q_n\leq\eta_n,
 \quad 0\leq n\leq j.
\]

For $0\leq n<j$, we have $v_{n+1}^\alpha=v_n^\alpha+u_n^\alpha<0$,
so $u_n^\alpha<-v_n^\alpha$.
The ratio $(-v)/\psi(v)$ is continuous on $[v^*,0)$ and tends to $1$
as $v\uparrow0$. It is therefore bounded on this interval, and
\[
 u_n^\alpha q_n
 \leq \frac{-v_n^\alpha}{\psi(v_n^\alpha)}\,\eta_n
 \leq C\eta_n.
\]
Since $[v_n^\alpha,v_{n+1}^\alpha]\subset[v^*,0]$,
the bounds in~\eqref{eq:Ra} and~\eqref{eq:Rbbound} hold uniformly
in $\alpha$, $n$ and $\varepsilon$ for $0\leq n<j$.
Applying them to~\eqref{eq:sub-eta-increment} gives
\[
\begin{aligned}
 |\eta_{n+1}-\eta_n|
 &\leq C u_n^\alpha p_n+C(u_n^\alpha)^2q_n\\
 &=C u_n^\alpha\bigl(p_n+u_n^\alpha q_n\bigr)
 \leq C u_n^\alpha\eta_n,\quad 0\leq n<j.
\end{aligned}
\]

Thus $\eta_{n+1}\leq(1+Cu_n^\alpha)\eta_n$ for $0\leq n<j$.
Iterating from $\eta_0=1$ and using $1+x\leq e^x$, we obtain
\[
 \eta_n\leq\prod_{\ell=0}^{n-1}(1+Cu_\ell^\alpha)
 \leq\exp\left(C\sum_{\ell=0}^{n-1}u_\ell^\alpha\right),
 \quad 0\leq n\leq j.
\]
Since $v_0^\alpha=v^*$ and $v_n^\alpha<0$ for $n\leq j$,
\[
 \sum_{\ell=0}^{n-1}u_\ell^\alpha
 =\sum_{\ell=0}^{n-1}(v_{\ell+1}^\alpha-v_\ell^\alpha)
 =v_n^\alpha-v^*\leq |v^*|.
\]
Hence $\eta_n\leq e^{C|v^*|}$ for all $0\leq n\leq j$.
Combining this uniform bound with the estimate on
$|\eta_{n+1}-\eta_n|$ gives
$|\eta_{n+1}(\alpha)-\eta_n(\alpha)|\leq C u_n^\alpha$ for $n<j$.
Thus, for $0\leq k\leq j$, the triangle inequality gives
\[
\begin{aligned}
 |\eta_j(\alpha)-\eta_k(\alpha)|
 &\leq \sum_{n=k}^{j-1}|\eta_{n+1}(\alpha)-\eta_n(\alpha)|\leq C\sum_{n=k}^{j-1}u_n^\alpha
 =C(v_j^\alpha-v_k^\alpha).
\end{aligned}
\]
Since $v_k^*\leq v_k^\alpha\leq v_j^\alpha<0$, we have
$v_j^\alpha-v_k^\alpha\leq -v_k^\alpha\leq -v_k^*$.
Hence $|\eta_j(\alpha)-\eta_k(\alpha)|\leq C(-v_k^*)$,
where the right-hand side is independent of $\alpha$ and $\varepsilon$.

For fixed $k$, continuity of $\eta_k$ at $u^*$ therefore gives
\[
 \limsup_{\varepsilon\downarrow0}
 \sup_{u^*\leq\alpha\leq u^*+\varepsilon}
 |\eta_j(\alpha)-c_E(v^*)|
 \leq C(-v_k^*)+|\eta_k(u^*)-c_E(v^*)|.
\]
Since $v_k^*\uparrow0$ and
$\eta_k(u^*)\to c_E(v^*)$ by Theorem~\ref{thm:certificate},
the right-hand side tends to zero as $k\to\infty$.
Integrating $G_j'=\eta_j$ now yields
\begin{equation}\label{eq:etransmit}
 G_j(u^*+\varepsilon)-G_j(u^*)
 =\int_{u^*}^{u^*+\varepsilon}\eta_j(\alpha)\d\alpha
 =c_E(v^*)\varepsilon+o(\varepsilon).
\end{equation}

To bound $G_j(u^*)$, we first estimate how close the critical orbit
is to zero at time $j$. At time $N=j+1$ the supercritical orbit has
reached the non-negative half-line, so the distance between the two
positions is at least $-v_N^*$.
Since $p_n\leq C$ for $n\leq j$, we have $q_N=\sum_{n=0}^j p_n\leq CN$.
Using $v_N^{\varepsilon+}\geq0$ and $v_N^*\sim-2/N$, we get
\[
 \frac{c}{N}\leq -v_N^*\leq v_N^{\varepsilon+}-v_N^*
 =\int_{u^*}^{u^*+\varepsilon}q_N(\alpha)\d\alpha\leq CN\varepsilon.
\]
It follows that $N^{-2}\leq C\varepsilon$ and hence
$N^{-1}=O(\sqrt\varepsilon)$.
Since $j=N-1$ and $N\to\infty$ as $\varepsilon\downarrow0$,
\[
 |v_j^*|\sim\frac{2}{j}\sim\frac{2}{N}
 =O(\sqrt\varepsilon).
\]
Since $u_j^*=h(v_j^*)$, it follows from~\eqref{eq:hlead} that
\[
 G_j(u^*)=h(v_j^*)-V(v_j^*)
 =O(|v_j^*|^3)=O(\varepsilon^{3/2}).
\]

The supercritical orbit crosses zero in a single step of length
$\rho_\varepsilon$ from $v_j^{\varepsilon+}$ to $v_N^{\varepsilon+}$.
To control $V(v_j^{\varepsilon+})$, we first bound this step length.
Integrating $p_j$ gives
\[
 \rho_\varepsilon=u_j^*+\int_{u^*}^{u^*+\varepsilon}p_j(\alpha)\d\alpha
 =O(\varepsilon),
\]
since $u_j^*=h(v_j^*)=O(\varepsilon)$.
By the definition of $N$ and the recursion,
\[
 v_j^{\varepsilon+}<0\leq v_N^{\varepsilon+},\quad
 -v_j^{\varepsilon+}+v_N^{\varepsilon+}=\rho_\varepsilon.
\]
Hence both $-v_j^{\varepsilon+}$ and $v_N^{\varepsilon+}$
are bounded above by $\rho_\varepsilon=O(\varepsilon)$.
By~\eqref{eq:Vlocal},
\[
 V(v_j^{\varepsilon+})
 =O((v_j^{\varepsilon+})^2)
 =O(\rho_\varepsilon^2)
 =O(\varepsilon^2).
\]

Substituting the estimates for $G_j(u^*)$ and $V(v_j^{\varepsilon+})$
together with~\eqref{eq:etransmit} into the initial decomposition gives
\[
 \rho_\varepsilon=G_j(u^*+\varepsilon)+V(v_j^{\varepsilon+})
 =c_E(v^*)\varepsilon+o(\varepsilon).
\]
Finally, $u_N^{\varepsilon+}=\rho_\varepsilon\Psi(v_N^{\varepsilon+})
=\rho_\varepsilon+O(\varepsilon^2)$, proving~\eqref{eq:rho}.
\eproof

Since $\rho_\varepsilon=\min_{n\geq0}u_n^{\varepsilon+}$,
comparing~\eqref{eq:rho} with~\cite[Eq.~(5.2)]{AHM} gives
\(
 c_\star(v^*)=c_E(v^*).
\)

\section{Precise free-energy asymptotics}\label{sec:bottleneck}
\setcounter{equation}{0}

We retain the notation of Section~\ref{sec:transmission} for the supercritical
orbit starting from $(u^*+\varepsilon,v^*)$.
Throughout this section, we write $c_\star:=c_E(v^*)>0$.
Constants $C,c$ without subscripts may depend on $v^*$ and $\Psi$, but not on $\varepsilon$. Constants with subscript $A$ may additionally depend on the fixed window width $A$.
Unless stated otherwise, every window estimate is understood by first fixing $A$ and then letting $\varepsilon\downarrow0$.

\subsection{Approximate energy conservation in the window}

Fix $A>0$ and set
\begin{equation}\label{eq:windowtimes}
 i_-=\inf\{n:v_n^{\varepsilon+}\ge-A\sqrt\varepsilon\},\quad
 i_+=\inf\{n:v_n^{\varepsilon+}\ge A\sqrt\varepsilon\}.
\end{equation}
The supercritical orbit satisfies $v_n^{\varepsilon+}\to+\infty$.
Since the positions are strictly increasing, both times are finite.

\begin{lem1}\label{lem:window}
For every fixed $A>0$, as $\varepsilon\downarrow0$,
\begin{flalign}
 &\begin{aligned}
 &\makebox[2.5em][l]{\textup{(i)}}v_{i_-}^{\varepsilon+}=-A\sqrt\varepsilon+O_A(\varepsilon),\quad
 v_{i_+}^{\varepsilon+}=A\sqrt\varepsilon+O_A(\varepsilon),\quad
 \max_{i_-\leq n\leq i_+}u_n^{\varepsilon+}=O_A(\varepsilon),\\[3pt]
 &\makebox[2.5em][l]{\textup{(ii)}}\max_{i_-\leq n\leq i_+}
 \bigl|E(u_n^{\varepsilon+},v_n^{\varepsilon+})-\rho_\varepsilon\bigr|
 =O_A(\varepsilon^{3/2}).
 \end{aligned}&&
\end{flalign}
\end{lem1}
\bproof
Fix $A>0$ and write $j=j_\varepsilon$, $N=N_\varepsilon$,
$E_n=E(u_n^{\varepsilon+},v_n^{\varepsilon+})$ and
$K_n=K(u_n^{\varepsilon+},v_n^{\varepsilon+})$.

\noindent\textup{(i)} To estimate the two endpoint positions, we need to bound
the steps that cross $-A\sqrt\varepsilon$ and $A\sqrt\varepsilon$.
We first bound $u_n^{\varepsilon+}$ for $i_-\leq n<i_+$ by comparing
$E_n$ and $K_n$ with their values at time $j$.

Since $v_j^{\varepsilon+}<0\leq v_N^{\varepsilon+}$ and
$v_N^{\varepsilon+}-v_j^{\varepsilon+}=u_j^{\varepsilon+}=\rho_\varepsilon$,
it follows from~\eqref{eq:rho} that
\[
 |v_j^{\varepsilon+}|+v_N^{\varepsilon+}=\rho_\varepsilon=O(\varepsilon).
\]
Since $v^*<0$ is fixed and
$\rho_\varepsilon=O(\varepsilon)=o(\sqrt\varepsilon)$,
for sufficiently small $\varepsilon$ we have
\[
 v^*<-A\sqrt\varepsilon<v_j^{\varepsilon+}<0
 \leq v_N^{\varepsilon+}<A\sqrt\varepsilon,
\]
so $1\leq i_-\leq j<N<i_+$ by~\eqref{eq:windowtimes}.
Since $V(v)=O(v^2)$ and $\psi(v)=O(|v|)$ near zero, we have
\[
\begin{aligned}
 E_j=\rho_\varepsilon-V(v_j^{\varepsilon+})
     =\rho_\varepsilon+O(\varepsilon^2),\quad K_j=E_j+\rho_\varepsilon\psi(v_j^{\varepsilon+})
     =\rho_\varepsilon+O(\varepsilon^2).
\end{aligned}
\]

For $i_-\leq n<i_+$, we have $|v_n^{\varepsilon+}|\leq A\sqrt\varepsilon$,
and hence $V(v_n^{\varepsilon+})=O_A(\varepsilon)$ uniformly in $n$.
For $i_-\leq n\leq j$, the monotonicity of $E_n$ gives
\[
 u_n^{\varepsilon+}=E_n+V(v_n^{\varepsilon+})
 \leq E_j+V(v_n^{\varepsilon+})=O_A(\varepsilon).
\]
For $N\leq n<i_+$, we use $K_n\leq K_j$ instead.
Since $\Psi(0)=1$ and $\Psi$ is continuous,
$2-\Psi(v_n^{\varepsilon+})\geq1/2$ for sufficiently small $\varepsilon$.
Thus
\[
 \frac12 u_n^{\varepsilon+}
 \leq u_n^{\varepsilon+}[2-\Psi(v_n^{\varepsilon+})]
 =K_n+V(v_n^{\varepsilon+})
 \leq K_j+V(v_n^{\varepsilon+})=O_A(\varepsilon).
\]
Together these estimates give
$\max_{i_-\leq n<i_+}u_n^{\varepsilon+}=O_A(\varepsilon)$.

We now extend this bound to $n=i_--1$. 
Since $A$ is fixed and $-A\sqrt\varepsilon\leq v_{i_-}^{\varepsilon+}<0$,
we have $v_{i_-}^{\varepsilon+}\to0$ as $\varepsilon\downarrow0$.
By continuity, $\Psi(v_{i_-}^{\varepsilon+})\to\Psi(0)=1$.
Thus $\Psi(v_{i_-}^{\varepsilon+})\geq1/2$ for all sufficiently small
$\varepsilon>0$, and the recursion gives
\[
 u_{i_--1}^{\varepsilon+}
 =\frac{u_{i_-}^{\varepsilon+}}{\Psi(v_{i_-}^{\varepsilon+})}
 \leq 2u_{i_-}^{\varepsilon+}=O_A(\varepsilon).
\]
By~\eqref{eq:windowtimes},
\[
 v_{i_--1}^{\varepsilon+}<-A\sqrt\varepsilon
 \leq v_{i_-}^{\varepsilon+},\quad
 v_{i_+-1}^{\varepsilon+}<A\sqrt\varepsilon
 \leq v_{i_+}^{\varepsilon+}.
\]
Combining these inequalities with the step size bound gives
\[
\begin{aligned}
 0&\leq v_{i_-}^{\varepsilon+}+A\sqrt\varepsilon
 <v_{i_-}^{\varepsilon+}-v_{i_--1}^{\varepsilon+}
 =u_{i_--1}^{\varepsilon+}=O_A(\varepsilon),\\
 0&\leq v_{i_+}^{\varepsilon+}-A\sqrt\varepsilon
 <v_{i_+}^{\varepsilon+}-v_{i_+-1}^{\varepsilon+}
 =u_{i_+-1}^{\varepsilon+}=O_A(\varepsilon).
\end{aligned}
\]

To extend the step size bound to $n=i_+$, note that
$v_{i_+}^{\varepsilon+}\to0$, so $\Psi(v_{i_+}^{\varepsilon+})\to1$. Hence
$u_{i_+}^{\varepsilon+}=u_{i_+-1}^{\varepsilon+}\Psi(v_{i_+}^{\varepsilon+})
=O_A(\varepsilon)$.

\medskip\noindent\textup{(ii)} By~(i), the total displacement across the window is
\[
 \sum_{k=i_-}^{i_+-1}u_k^{\varepsilon+}
 =v_{i_+}^{\varepsilon+}-v_{i_-}^{\varepsilon+}
 =2A\sqrt\varepsilon+O_A(\varepsilon).
\]
All intervals $[v_k^{\varepsilon+},v_{k+1}^{\varepsilon+}]$ in this sum
lie in a fixed compact neighborhood of zero for small $\varepsilon$.
Using~\eqref{eq:Edrift}, \eqref{eq:Rbound} and the step size bound in~(i), we obtain
\[
\begin{aligned}
 0\leq E_{i_+}-E_{i_-}
 &=\sum_{k=i_-}^{i_+-1}R(u_k^{\varepsilon+},v_k^{\varepsilon+})
 \leq C\sum_{k=i_-}^{i_+-1}(u_k^{\varepsilon+})^2\\
 &\leq C\left(\max_{i_-\leq k<i_+}u_k^{\varepsilon+}\right)
 \sum_{k=i_-}^{i_+-1}u_k^{\varepsilon+}
 =O_A(\varepsilon^{3/2}).
\end{aligned}
\]
Since $E_n$ is non-decreasing and $i_-\leq j<i_+$, for every
$i_-\leq n\leq i_+$ we obtain
\[
 |E_n-\rho_\varepsilon|
 \leq E_{i_+}-E_{i_-}+|E_j-\rho_\varepsilon|
 =O_A(\varepsilon^{3/2})+O(\varepsilon^2)
 =O_A(\varepsilon^{3/2}).
\]
\eproof

\begin{pro1}\label{prop:windowintegral}
Under the setting of Lemma \ref{lem:window}, for every fixed $A>0$, as $\varepsilon\downarrow0$,
\begin{equation}\label{eq:windowintegral}
 \sqrt\varepsilon\,(i_+-i_-)
 \longrightarrow J_A:=\int_{-A}^{A}\frac{\d x}{c_\star+x^2/2}.
\end{equation}
\end{pro1}
\bproof
For $i_-\leq n<i_+$, we have $|v_n^{\varepsilon+}|\leq A\sqrt\varepsilon$.
Thus~\eqref{eq:Vlocal} and Lemma~\ref{lem:window}(ii) give, uniformly in $n$,
\[
\begin{aligned}
 u_n^{\varepsilon+}
 &=E(u_n^{\varepsilon+},v_n^{\varepsilon+})+V(v_n^{\varepsilon+})=\rho_\varepsilon+\frac{(v_n^{\varepsilon+})^2}{2}
   +O_A(\varepsilon^{3/2}).
\end{aligned}
\]
Set $x_n=v_n^{\varepsilon+}/\sqrt\varepsilon$. By the recursion,
\[
 x_{n+1}-x_n
 =\frac{v_{n+1}^{\varepsilon+}-v_n^{\varepsilon+}}{\sqrt\varepsilon}
 =\frac{u_n^{\varepsilon+}}{\sqrt\varepsilon}.
\]
Dividing the estimate for $u_n^{\varepsilon+}$ by $\varepsilon$, we obtain
\[
 \frac{u_n^{\varepsilon+}}{\varepsilon}
 =\frac{\rho_\varepsilon}{\varepsilon}
 +\frac{x_n^2}{2}+O_A(\sqrt\varepsilon)
\]
uniformly for $i_-\leq n<i_+$. Hence
\[
 \max_{i_-\leq n<i_+}
 \left|\frac{u_n^{\varepsilon+}}{\varepsilon}
 -c_\star-\frac{x_n^2}{2}\right|
 \leq\left|\frac{\rho_\varepsilon}{\varepsilon}-c_\star\right|
 +C_A\sqrt\varepsilon.
\]
By~\eqref{eq:rho}, $\rho_\varepsilon/\varepsilon\to c_E(v^*)=c_\star$
as $\varepsilon\downarrow0$, so the right-hand side tends to zero.
Thus, uniformly for $i_-\leq n<i_+$,
\begin{equation}\label{eq:rescaled}
 \frac{u_n^{\varepsilon+}}{\varepsilon}=c_\star+\frac{x_n^2}{2}+o_A(1).
\end{equation}

We now express the rescaled time spent in the window as a Riemann sum.
Each step contributes $\sqrt\varepsilon$ to this time.
Since $x_{n+1}-x_n=u_n^{\varepsilon+}/\sqrt\varepsilon$, we have
\[
 \sqrt\varepsilon\,(i_+-i_-)
 =\sum_{n=i_-}^{i_+-1}\sqrt\varepsilon
 =\sum_{n=i_-}^{i_+-1}
 \frac{\varepsilon}{u_n^{\varepsilon+}}(x_{n+1}-x_n).
\]

To estimate the coefficients in this sum, note that~\eqref{eq:rescaled}
and $c_\star>0$ imply $u_n^{\varepsilon+}/\varepsilon\geq c_\star/2$
for all $i_-\leq n<i_+$ and sufficiently small $\varepsilon$.
Hence, uniformly in $n$,
\[
\begin{aligned}
 \left|\frac{\varepsilon}{u_n^{\varepsilon+}}
 -\frac{1}{c_\star+x_n^2/2}\right|
 &=\frac{\left|u_n^{\varepsilon+}/\varepsilon-c_\star-x_n^2/2\right|}
 {(u_n^{\varepsilon+}/\varepsilon)(c_\star+x_n^2/2)}\leq\frac{2}{c_\star^2}
 \left|\frac{u_n^{\varepsilon+}}{\varepsilon}-c_\star-\frac{x_n^2}{2}\right|
 =o_A(1).
\end{aligned}
\]

By Lemma~\ref{lem:window}(i),
\[
 x_{i_-}=-A+O_A(\sqrt\varepsilon),\quad
 x_{i_+}=A+O_A(\sqrt\varepsilon).
\]
Since the increments $x_{n+1}-x_n$ are positive, the total error
is bounded by the largest error in the coefficients times the total
displacement. Thus
\[
\begin{aligned}
 \left|\sqrt\varepsilon\,(i_+-i_-)
 -\sum_{n=i_-}^{i_+-1}\frac{x_{n+1}-x_n}{c_\star+x_n^2/2}\right|&\leq \max_{i_-\leq n<i_+}
 \left|\frac{\varepsilon}{u_n^{\varepsilon+}}
 -\frac{1}{c_\star+x_n^2/2}\right|
 \sum_{n=i_-}^{i_+-1}(x_{n+1}-x_n)\\
 &=o_A(1)\,(x_{i_+}-x_{i_-})=o_A(1).
\end{aligned}
\]
Finally, Lemma~\ref{lem:window}(i) also gives
\[
 \max_{i_-\leq n<i_+}(x_{n+1}-x_n)
 =\frac{1}{\sqrt\varepsilon}
 \max_{i_-\leq n<i_+}u_n^{\varepsilon+}
 =O_A(\sqrt\varepsilon)\longrightarrow0,
 \quad \varepsilon\downarrow0.
\]
Thus the mesh tends to zero and the endpoints tend to $-A$ and $A$.
Since $x\mapsto 1/(c_\star+x^2/2)$ is continuous, the left Riemann sum
converges to the integral in~\eqref{eq:windowintegral}, proving the claim.
\eproof

\subsection{The escape time}

Set 
\[n_*=\inf\{n:u_n^{\varepsilon+}\geq1,\ v_n^{\varepsilon+}\geq0\}.\]
Since $v_{N_\varepsilon+1}^{\varepsilon+}>0$ and $\Psi$ is non-decreasing,
we have $u_{n+1}^{\varepsilon+}/u_n^{\varepsilon+}
=\Psi(v_{n+1}^{\varepsilon+})\geq\Psi(v_{N_\varepsilon+1}^{\varepsilon+})>1$
for all $n\geq N_\varepsilon$.
Hence $u_n^{\varepsilon+}\to\infty$ as $n\to\infty$, so $n_*<\infty$.
For fixed $A>0$ and sufficiently small $\varepsilon$,
Lemma~\ref{lem:window}(i) gives $u_n^{\varepsilon+}\leq C_A\varepsilon<1$
for $N_\varepsilon\leq n\leq i_+$.
Since $v_n^{\varepsilon+}<0$ for $n<N_\varepsilon$,
the definition of $n_*$ gives $n_*>i_+$.

\begin{pro1}\label{prop:fulltime}
Under the setting of Proposition \ref{prop:windowintegral}, as $\varepsilon\downarrow0$,
\begin{equation}\label{eq:fulltime}
 \sqrt\varepsilon\,n_*\longrightarrow
 \int_{\mathbb{R}}\frac{\d x}{c_\star+x^2/2}
 =\pi\sqrt{\frac2{c_\star}}.
\end{equation}
\end{pro1}
\bproof
By~\cite[Theorem 1.4]{AHM}, $v_n^*\sim-2/n$ as $n\to\infty$.
Hence there exists a constant $C_0>0$, independent of $A$ and $\varepsilon$,
such that $v_n^*\geq-C_0/(n+1)$ for all $n\geq0$.
Since $v_n^{\varepsilon+}\ge v_n^*$, for $n+1\ge C_0/(A\sqrt\varepsilon)$ we already have
$v_n^{\varepsilon+}\ge-A\sqrt\varepsilon$. Hence
\begin{equation}\label{eq:negativeouter}
 i_-\le \frac{C_0}{A\sqrt\varepsilon}+1.
\end{equation}

Our definition of $n_*$ agrees with~\cite[Eq.~(4.14)]{AHM}, and
$N_\varepsilon$ is denoted by $N'_0$ in~\cite[Lemma~4.5]{AHM}. Since $i_+>N_\varepsilon$,
that lemma applied at $k=i_+$ gives
\begin{equation}\label{eq:positiveouter}
 0\leq n_*-i_+\leq\frac{C}{v_{i_+}^{\varepsilon+}}
 \leq\frac{C}{A\sqrt\varepsilon},
\end{equation}
where $C$ is independent of $A$ and $\varepsilon$.
Adding~\eqref{eq:negativeouter} and~\eqref{eq:positiveouter}, we obtain
\[
 0\leq\sqrt\varepsilon\,n_*-\sqrt\varepsilon\,(i_+-i_-)
 \leq\frac{C_0+C}{A}+\sqrt\varepsilon.
\]
For fixed $A$, Proposition~\ref{prop:windowintegral} therefore gives
\[
 J_A\leq\liminf_{\varepsilon\downarrow0}\sqrt\varepsilon\,n_*
 \leq\limsup_{\varepsilon\downarrow0}\sqrt\varepsilon\,n_*
 \leq J_A+\frac{C_0+C}{A}.
\]
Letting $A\to\infty$ proves~\eqref{eq:fulltime}.
\eproof

\subsection{Free energy and duality}

\medskip\noindent\textit{Proof of Theorem~\ref{thm:super}.~}
By~\cite[Lemma 5.1]{AHM}, the free energy satisfies
\[
 F(1,0)m^{-n_*}\leq F(u^*+\varepsilon,v^*)
 \leq\max(u^*+\varepsilon,1)m^{-n_*+1}.
\]
Since $F(1,0)>0$, taking logarithms for $0<\varepsilon\leq1$ gives
\[
 \log F(1,0)
 \le \log F(u^*+\varepsilon,v^*)+n_*\log m
 \le \log\max(u^*+1,1)+\log m.
\]
Both ends are constants independent of $\varepsilon$, hence
\[
 \log F(u^*+\varepsilon,v^*)=-n_*\log m+O(1).
\]
Multiplying by $\sqrt\varepsilon$ and using \eqref{eq:fulltime} gives \eqref{eq:DRmain}.

\qed

\medskip\noindent\textit{Proof of Corollary~\ref{cor:duality}.~}
By~\eqref{eq:kappasqrt} and~\eqref{eq:DRmain}, as $\varepsilon\downarrow0$,
\[
 \frac{\kappa^-_\varepsilon}{\sqrt{\varepsilon}}\longrightarrow
 \sqrt{2c_E(v^*)},\quad
 \sqrt{\varepsilon}\log\frac{1}{F^+_\varepsilon}
 \longrightarrow\pi\sqrt{\frac{2}{c_E(v^*)}}\log m.
\]
Multiplying these limits gives~\eqref{eq:duality}.
\qed

\bigskip

\textbf{Acknowledgements.~} I am grateful to Professor Xinxing Chen for raising the problem studied in this paper, for many enlightening discussions, and for valuable advice on the writing of the manuscript.
I would also like to thank Professor Zenghu Li for helpful discussions.

\textbf{Data Availability Statement.~} Data sharing not applicable to this article as no datasets were generated or analyzed during the current study.

\textbf{Conflict of Interest Statement.~} The author declares no conflict of interest.

\renewcommand{\refname}{References}

\end{document}